\documentclass[12pt,reqno]{amsart}
\usepackage[margin=1in]{geometry}
\usepackage{amsmath,amssymb,amsthm}
\usepackage[colorlinks=true,linkcolor=blue,citecolor=blue,urlcolor=blue]{hyperref}
\usepackage{aliascnt}
\usepackage{booktabs,array,longtable}
\usepackage{microtype}
\usepackage{enumitem}
\usepackage{url}

\newtheorem{theorem}{Theorem}[section]
\newaliascnt{lemma}{theorem}
\newtheorem{lemma}[lemma]{Lemma}
\aliascntresetthe{lemma}
\newaliascnt{proposition}{theorem}

\aliascntresetthe{proposition}
\newaliascnt{corollary}{theorem}
\newtheorem{corollary}[corollary]{Corollary}
\aliascntresetthe{corollary}
\newaliascnt{remark}{theorem}

\aliascntresetthe{remark}
\newaliascnt{definition}{theorem}
\newtheorem{definition}[definition]{Definition}
\aliascntresetthe{definition}
\theoremstyle{definition}
\newtheorem{example}[theorem]{Example}
\newcommand{\C}{\mathbb C}
\newcommand{\Q}{\mathbb Q}
\newcommand{\Z}{\mathbb Z}
\newcommand{\R}{\mathbb R}
\newcommand{\supp}{\operatorname{supp}}

\usepackage{etoolbox}

\makeatletter
\patchcmd{\@setauthors}
  {\MakeUppercase{\authors}}
  {\authors}
  {}{}
\makeatother

\makeatletter
\patchcmd{\@settitle}
  {\uppercasenonmath\@title}
  {}{}{}
\makeatother

\numberwithin{equation}{section}

\allowdisplaybreaks[1]

\title{Constrained Cyclic Roots of Prime-Power Length and Uniform Mixing}

\author{
Wee Chong Aw\textsuperscript{a}
\qquad
Xiwang Cao\textsuperscript{b}
\qquad
Cheng Yeaw Ku\textsuperscript{c}
}

\thanks{
\textsuperscript{a}
Division of Mathematical Sciences,
Nanyang Technological University,
Singapore 637371, Singapore.
Email: \texttt{weechong001@e.ntu.edu.sg}
}

\thanks{
\textsuperscript{b}
Department of Mathematics, Nanjing University of Aeronautics and Astronautics, Nanjing 210016, China
Email: \texttt{xwcao@nuaa.edu.cn}
}

\thanks{
\textsuperscript{c}
 Division of Mathematical Sciences,
Nanyang Technological University,
Singapore 637371, Singapore.
Email: \texttt{cyku@ntu.edu.sg}
}
\begin{document}
\date{}

\begin{abstract}
We prove that cyclic-root systems of prime-power length $p^m$
with prescribed coset products have finite fibres, with
algebraic coordinates whenever the products are algebraic.
More strongly, the coset-product map is proper. Our proof
extends Haagerup's limiting argument using balanced separators
and universal Fourier sampling. As an application, we show that among circulant graphs of 
prime-power order whose connection sets consist entirely of 
units, only $K_2$, $K_3$ and $C_4$ admit instantaneous uniform 
mixing. Combined with the recent approximate mixing theorem of Cao and Zhu \cite{CZ}, our result shows that cycles of odd prime-square order come arbitrarily close to uniform mixing but never attain it. In contrast to the recent approach to the general cycle uniform 
mixing conjecture based on Schanuel's conjecture, our proof for 
prime-power cycles uses only classical transcendence theory, 
together with Fourier analysis.
\end{abstract}

\maketitle
\pagestyle{plain}

\section{Introduction}

Let $X$ be a finite simple graph with adjacency matrix $A$ and $n$ vertices. Its continuous-time quantum walk is described by the unitary transition matrix
\[
 U(t)=\exp(itA),\qquad t\in\R.
\]
If the initial state is the coordinate vector at a vertex $v$, then the probability of observing the walk at a vertex $u$ at time $t$ is $|U(t)_{u,v}|^2$. We say that $X$ admits \emph{instantaneous uniform mixing} if, for some $\tau>0$,
\begin{equation}\label{eq:mix}
 |U(\tau)_{u,v}|^2=\frac1n\qquad\text{for all }u,v\in V(X).
\end{equation}
Thus uniform mixing is equivalent to $\sqrt n\,U(\tau)$ being a complex Hadamard matrix, that is, a matrix with unimodular entries and mutually orthogonal rows.

The cycles $C_3$ and $C_4$ admit uniform mixing. Ahmadi, Belk, Tamon and Wendler \cite{ABTW} conjectured that no other cycle does. Godsil, Mullin and Roy \cite{GMR} excluded even cycles of length at least six and cycles of prime length at least five. More recently, Cao and Zhu \cite{CZ} excluded $C_9$ and $C_{15}$; Gray, Patel and Young \cite{GPY} also gave a proof for $C_9$.

The status of the general cycle conjecture changed substantially recently in December 2026, when Ye \cite{Ye} announced and formalized in Lean a proof excluding every odd cycle of length at least five under Schanuel's conjecture, along with an unconditional exclusion of even cycles of length at least six. Separately, OpenAI \cite{OpenAISchanuel} has released a manuscript claiming a proof of Schanuel's conjecture. Sutherland's verification report \cite{Sutherland} records successful independent machine checks of the relevant Schanuel challenge statement and proof, while distinguishing formal verification from the assessment of the human-readable mathematical claims. The two results, taken together, would establish the entire cycle classification. In a closely related preprint dated December 20, 2026, Balani \cite{Balani} also independently resolved the cycle uniform mixing conjecture conditional on Schanuel's conjecture. He further established an unconditional quantitative obstruction to approximate uniform mixing on even
cycles of length at least six. Both results are
formalized in Lean.

Despite these recent advances, the problem of
characterizing uniform mixing on more general
circulant graphs remains open, as discussed in
\cite[Section~7]{Ye}.

The present paper provides an unconditional approach at
prime-power order, relying only on classical mathematical
tools and requiring neither Schanuel's conjecture nor
computer-assisted verification. Our aim is not only
to explain why the prime-power cycle problem admits
a proof using classical transcendence theory and
Fourier analysis, but also to develop a framework
applicable beyond cycles. The key question is whether
the natural product constraints imposed by the
spectrum restore finiteness of cyclic roots at
composite prime-power order. Answering this question
yields a structural result about cyclic-root varieties
and, as an application, a complete classification
of unit-supported circulants of prime-power order
admitting instantaneous uniform mixing.

Following the spectral-phase formulation of Cao and Zhu
\cite[Theorem~2.3 and equation~(1)]{CZ}, we study the uniform
mixing problem through a classical cyclic-root system.
For an integer $n\geq 2$, index vectors by the additive group
$\Z_n=\Z/n\Z$. Consider the Laurent polynomial equations
\begin{equation}\label{eq:cyclic}
    \sum_{j\in\Z_n}\frac{z_{j+\ell}}{z_j}=0
    \qquad(\ell\in\Z_n\setminus\{0\}),
\end{equation}
with $z_j\in\C^\times=\C\setminus\{0\}$.
These are the autocorrelation equations satisfied by the
spectral phases $z_j=e^{it\lambda_j}$ of a cycle whenever
uniform mixing occurs.

The system \eqref{eq:cyclic} is a reformulation of the
classical cyclic $n$-root equations
\begin{equation}\label{eq:classical-cyclic}
    \sum_{j\in\Z_n}\prod_{r=0}^{\ell-1}x_{j+r}=0
    \qquad(1\leq \ell\leq n-1),
    \qquad
    \prod_{j\in\Z_n}x_j=1,
\end{equation}
where all subscripts are taken modulo $n$.

Indeed, given a solution $z$ of \eqref{eq:cyclic}, set
\[
    x_j=\frac{z_{j+1}}{z_j}
    \qquad(j\in\Z_n).
\]
By telescoping, we have
\[
    \prod_{r=0}^{\ell-1}x_{j+r}
    =
    \frac{z_{j+1}}{z_j}
    \frac{z_{j+2}}{z_{j+1}}
    \cdots
    \frac{z_{j+\ell}}{z_{j+\ell-1}}
    =
    \frac{z_{j+\ell}}{z_j}.
\]
Consequently, \eqref{eq:cyclic} yields
\[
    \sum_{j\in\Z_n}\prod_{r=0}^{\ell-1}x_{j+r}
    =
    \sum_{j\in\Z_n}\frac{z_{j+\ell}}{z_j}
    =0
    \qquad(1\leq\ell\leq n-1).
\]
Moreover, the cyclic indexing gives
\[
    \prod_{j\in\Z_n}x_j
    =
    \frac{z_1}{z_0}
    \frac{z_2}{z_1}
    \cdots
    \frac{z_0}{z_{n-1}}
    =1.
\]
Thus $x$ is a solution of the classical cyclic $n$-root
equations \eqref{eq:classical-cyclic}.

Conversely, given a solution $x$ of
\eqref{eq:classical-cyclic}, choose any $c\in\C^\times$
and define
\[
    z_0=c,\qquad
    z_k=c\prod_{r=0}^{k-1}x_r
    \qquad(1\leq k\leq n-1).
\]
The condition $\prod_{j\in\Z_n}x_j=1$ ensures consistency
with cyclic indexing, since
\[
    z_n=c\prod_{r=0}^{n-1}x_r=c=z_0.
\]
It follows that $x_j=z_{j+1}/z_j$ for every $j\in\Z_n$.
Reversing the telescoping argument shows that $z$ satisfies
\eqref{eq:cyclic}.

Hence the two systems are equivalent up to multiplication
of all the $z_j$ by a common nonzero scalar. In particular,
imposing the normalization $z_0=1$ gives a one-to-one
correspondence between their solution sets.

We prefer the formulation \eqref{eq:cyclic} because its
variables are directly the spectral phases of the quantum
walk, and because it allows us to exploit both Fourier
analysis and the multiplicative constraints arising from
relations among the eigenvalues.

Our first ingredient is the finiteness method developed by
Haagerup \cite[Lemma~3.4 and Theorem~3.5]{Haagerup}
in his study of cyclic roots. The underlying idea is to
convert the existence of infinitely many normalized cyclic
roots into a Fourier-theoretic obstruction. More precisely,
by suitably normalizing an escaping sequence of solutions
and passing to a convergent subsequence, Haagerup obtains
two nonzero vectors $f,g\in\C^n$ satisfying
\[
    f_jg_j=0
    \qquad(j\in\Z_n)
\]
and
\[
    \widehat f(r)\widehat g(-r)=0
    \qquad(r\in\Z_n).
\]
The first identity says that $f$ and $g$ have disjoint
supports, while the second says that the supports of their
Fourier transforms are disjoint after reflection of one
of the frequency sets. Consequently,
\[
    |\supp(f)|+|\supp(g)|\leq n
\]
and
\[
    |\supp(\widehat f)|+|\supp(\widehat g)|\leq n.
\]

When $n=p$ is prime, these inequalities are incompatible
with the additive uncertainty principle
\[
    |\supp(h)|+|\supp(\widehat h)|
    \geq p+1
    \qquad(h\neq 0),
\]
which follows from Chebotarev's theorem on the nonvanishing
of square Fourier minors
\cite[Proposition~3.3]{Haagerup}. The uncertainty principle was also proved independently by Tao, see \cite[Theorem~1.1]{Tao}.
Indeed, applying the uncertainty inequality separately
to $f$ and $g$ gives
\[
    2p+2
    \leq
    |\supp(f)|+|\supp(\widehat f)|
    +|\supp(g)|+|\supp(\widehat g)|
    \leq 2p,
\]
a contradiction. This establishes the finiteness of
normalized cyclic roots at prime orders without explicitly
solving the defining polynomial equations.

Haagerup also employs a related limiting argument to
establish properness of a polynomial map
\cite[Lemma~5.1]{Haagerup}.
Godsil, Mullin and Roy \cite[Theorem~7.4]{GMR} subsequently exploit
prime-order finiteness, together with the
Gelfond--Schneider theorem, to rule out instantaneous
uniform mixing on prime cycles of order at least five.

At composite orders, however, the preceding argument
breaks down: two nonzero vectors may have disjoint
supports in both the time and frequency domains.
The obstruction to extending Haagerup's unrestricted
finiteness argument is discussed by Zhou \cite{Zhou}.
Indeed, when $n$ is divisible by a nontrivial square,
the classical cyclic-root equations admit continuous
families of solutions \cite{BS} (see also the discussion in \cite{FR}). 

Thus, a direct extension of Haagerup's finiteness theorem
to prime-power orders is not possible. The crucial
observation of the present paper is that the cyclic roots
arising from quantum walks satisfy additional multiplicative
constraints. Rather than attempting to establish finiteness
of the entire cyclic-root variety, we exploit these
constraints to obtain additional structural information
about the supports of the limiting vectors $f$ and $g$.
As we shall see, this information is sufficient to restore
the Fourier-theoretic contradiction at prime-power orders.

The second ingredient is the set of additional product equations satisfied by the phases of a quantum walk on a prime-power cycle. These constraints are already implicit in Cao and Zhu's proof for $C_9$ and arise from cyclotomic relations. Write $n=p^m$ and $q=p^{m-1}$. For $0\leq a<q$, put
\begin{equation}\label{eq:blocks}
 R_a=\{a,a+q,\ldots,a+(p-1)q\}\subseteq\Z_n.
\end{equation}
These are the cosets of the subgroup of order $p$ in $\Z_n$. The extra constraints are $\prod_{j\in R_a}z_j=1$ for every $a$. They follow from the sum of the eigenvalues within each coset being zero.

To make the connection with Cao and Zhu explicit, consider $C_9$. In their proof of Theorem~2.4 \cite{CZ}, they use the relations $\lambda_0=2$, $\lambda_3=-1$, $\lambda_1+\lambda_2+\lambda_4=0$, and $\lambda_j=\lambda_{9-j}$. With $u=e^{-it}$, $v=e^{it\lambda_1}$ and $w=e^{it\lambda_2}$, their phase parametrization (with renamed parameters) is
\[
 (z_0,\ldots,z_8)=(u^{-2},v,w,u,(vw)^{-1},(vw)^{-1},u,w,v).
\]
In particular, it satisfies
\[
 z_0z_3z_6=z_1z_4z_7=z_2z_5z_8=1,
\]
which are exactly the coset-product constraints for $p=3$ and $m=2$. Cao and Zhu also study the spectral relations for general odd prime powers in their Lemma~4.1 and impose the corresponding product identities on their candidate phases for approximate mixing on $C_{p^2}$ in Proposition~5.1.

Thus both the autocorrelation equations and the underlying spectral product constraints have precedents. While Cao and Zhu's proof for $C_9$ uses a Gr\"obner basis calculation, we show that the product constraints alone suffice to restore finiteness at every prime-power order. Our main algebraic result is the following stronger statement.

\begin{theorem}\label{thm:finitenessintro}
Let $n=p^m$, where $p$ is prime and $m\geq1$. For any $c_0,\ldots,c_{q-1}\in\C^\times$, the system \eqref{eq:cyclic} together with
\begin{equation}\label{eq:prod}
 \prod_{j\in R_a}z_j=c_a\qquad(0\leq a<q)
\end{equation}
has only finitely many solutions in $(\C^\times)^n$. If the $c_a$ are algebraic, then all coordinates of all solutions are algebraic.
\end{theorem}

In fact, we establish properness of the map sending a solution of \eqref{eq:cyclic} to its vector of coset products (Theorem~\ref{thm:proper}). For the Fourier-analytic part, we use the universal sampling characterization and uncertainty bounds of Osgood, Siripuram and Wu \cite[Theorems~4 and~9]{OSW}. The new ingredient in our adaptation of Haagerup's argument is to retain the block-product information through normalized logarithmic growth rates. Their blockwise zero sums give a balanced separator of the extremal supports (Lemma~\ref{lem:separator}). This separator is universal for the Fourier matrix; the resulting uncertainty bounds then rule out Haagerup's limiting configuration. Thus our contribution is the bridge between the spectral product constraints and the existing Fourier uncertainty theory, and the constrained finiteness and uniform mixing results that follow from it.

The same argument applies to a wider class of graphs. For a symmetric connection set $D\subseteq\Z_n\setminus\{0\}$, write $\operatorname{Cay}(\Z_n,D)$ for the circulant graph in which $u$ and $v$ are adjacent when $v-u\in D$.

\begin{theorem}\label{thm:circulantintro}
Let $n=p^m$ and let $D$ be a nonempty symmetric subset of the units of $\Z_n$. If $X=\operatorname{Cay}(\Z_n,D)$ admits instantaneous uniform mixing, then all adjacency eigenvalues of $X$ are integers.
\end{theorem}

We call the circulants in this theorem \emph{unit-supported}. When $n$ is prime, every nonempty connection set is unit-supported. At composite prime-power order this is a substantial, but proper, subclass of the connected circulants: it includes cycles and, for example, the graphs with connection sets $\{\pm1,\pm2\}$ for odd $p$ and $n\geq5$. The integrality obstruction leads to a complete classification within this subclass.

\begin{theorem}\label{cor:class}
Let $n=p^m\geq2$ and $D$ be a nonempty symmetric subset of the units modulo $n$. Then $\operatorname{Cay}(\Z_n,D)$ admits instantaneous uniform mixing if and only if it is $K_2$, $K_3$ or $C_4$.
\end{theorem}

\begin{corollary}\label{thm:main}
Let $n\geq3$ be a prime power. The cycle $C_n$ admits instantaneous uniform mixing if and only if $n\in\{3,4\}$.
\end{corollary}

The cycle result is thus a special case, not the limit of the method. Moreover, combining it with the approximation theorem of Cao and Zhu \cite{CZ} shows that odd prime-square cycles admit arbitrarily accurate approximate uniform mixing without exact uniform mixing.

Sections~\ref{sec:fourier}--\ref{sec:finiteness} develop
the Fourier-analytic and combinatorial tools needed to
establish the properness and finiteness results.
Section~\ref{sec:applications} applies these results to
the study of uniform mixing on prime-power circulants.


\section{Fourier transforms and universal sampling sets}\label{sec:fourier}

Throughout, $\zeta=\exp(2\pi i/n)$. The unnormalized Fourier matrix of order $n$ is given by
\[
F=(\zeta^{rj})_{r,j\in\Z_n}
=
\begin{pmatrix}
1 & 1 & 1 & \cdots & 1\\
1 & \zeta & \zeta^2 & \cdots & \zeta^{n-1}\\
1 & \zeta^2 & \zeta^4 & \cdots & \zeta^{2(n-1)}\\
\vdots & \vdots & \vdots & \ddots & \vdots\\
1 & \zeta^{n-1} & \zeta^{2(n-1)} & \cdots &
\zeta^{(n-1)^2}
\end{pmatrix}.
\]
Since $F^*F=FF^*=nI$, we have
\[
F^{-1}=\frac{1}{n}F^*.
\]
Given a vector $f\in\C^n$, its Fourier transform is simply $\hat{f} = Ff$, i.e.
\[
 \widehat f(r)=\sum_{j\in\Z_n}f_j\zeta^{rj}. \]
Consequently, the Fourier inversion formula is
 \[
 f_j=\frac1n\sum_{r\in\Z_n}\widehat f(r)\zeta^{-rj}.
\]
The support of $f$ is the set $\supp(f)=\{j:f_j\neq0\}$.

\begin{lemma}[Correlation identity]\label{lem:corr}
For $f,g\in\C^n$, define $h\in\C^n$ by
\[
    h_\ell=\sum_{j\in\Z_n}f_{j+\ell}g_j.
\]
Then
\[
 \widehat h(r)=\widehat f(r)\widehat g(-r).
\]
In particular, if $h_\ell=0$ for every $\ell$, then
\begin{equation}\label{eq:supportupper}
 |\supp(\widehat f)|+|\supp(\widehat g)|\leq n.
\end{equation}
\end{lemma}
\begin{proof}
By the definition of the Fourier transform, we have
\begin{align*}
    \widehat h(r)
    &=\sum_{\ell\in\Z_n}h_\ell\zeta^{r\ell}\\
    &=\sum_{\ell\in\Z_n}\sum_{j\in\Z_n}
      f_{j+\ell}g_j\zeta^{r\ell}\\
    &=\sum_{j\in\Z_n}\sum_{\ell\in\Z_n}
      f_{j+\ell}g_j\zeta^{r\ell}.
\end{align*}
For each fixed $j\in\Z_n$, make the change of variable
$k=j+\ell$, so that $\ell=k-j$. Since addition by $j$
is a bijection on $\Z_n$, the variable $k$ runs through
all elements of $\Z_n$ as $\ell$ does. Hence
\begin{align*}
    \widehat h(r)
    &=\sum_{j\in\Z_n}\sum_{k\in\Z_n}
      f_kg_j\zeta^{r(k-j)}\\
    &=\sum_{j\in\Z_n}\sum_{k\in\Z_n}
      f_kg_j\zeta^{rk}\zeta^{-rj}\\
    &=\left(\sum_{k\in\Z_n}f_k\zeta^{rk}\right)
      \left(\sum_{j\in\Z_n}g_j\zeta^{-rj}\right)\\
    &=\widehat f(r)\widehat g(-r),
\end{align*}
as claimed.

Now suppose that $h_\ell=0$ for every $\ell\in\Z_n$.
Then $\widehat h(r)=0$ for every $r\in\Z_n$, and the
correlation identity gives
\[
    \widehat f(r)\widehat g(-r)=0
    \qquad(r\in\Z_n).
\]
Thus, whenever $\widehat f(r)\neq 0$, we must have
$\widehat g(-r)=0$. Equivalently,
\[
    \supp(\widehat f)\cap
    \bigl(-\supp(\widehat g)\bigr)=\varnothing,
\]
where
\[
    -\supp(\widehat g)
    =\{-r:r\in\supp(\widehat g)\}.
\]
Since these two sets are disjoint subsets of $\Z_n$ and $|\supp(\widehat g)| = |-\supp(\widehat g)| $,
we obtain
\[
    |\supp(\widehat f)|+|\supp(\widehat g)|\leq n,
\]
as required.
\end{proof}

The preceding lemma provides an upper bound on the combined
Fourier support sizes of two vectors whose cyclic correlation
vanishes identically. To obtain a contradictory lower bound,
we shall exploit the nonvanishing of certain square minors
of the Fourier matrix.

For subsets $S,T\subseteq\Z_n$, let $F[S,T]$ denote the
submatrix of $F$ obtained by selecting the rows indexed by
$S$ and the columns indexed by $T$.

\begin{definition}[Universal sampling set]
A subset $S\subseteq\Z_n$ of size $d$ is called
a \emph{universal sampling set} if
\[
    \det F[S,T]\neq 0
\]
for every subset $T\subseteq\Z_n$ of size $d$.
\end{definition}

When $n$ is prime, Chebotarev's theorem \cite[Proposition~3.3]{Haagerup}
asserts that every square minor of the Fourier matrix is nonzero. Thus every
subset of $\Z_n$ is a universal sampling set.

For composite $n$, however, this property no longer holds.
For example, when $n=4$, the unnormalized Fourier matrix is
\[
    F=
    \begin{pmatrix}
        1&1&1&1\\
        1&i&-1&-i\\
        1&-1&1&-1\\
        1&-i&-1&i
    \end{pmatrix}.
\]
Taking $S=T=\{0,2\}$ gives
\[
    F[S,T]=
    \begin{pmatrix}
        1&1\\
        1&1
    \end{pmatrix},
\]
which is singular. Hence $\{0,2\}$ is not a universal
sampling set.

Nevertheless, at prime-power orders, universal sampling
sets admit a remarkably simple combinatorial
characterization, due to Osgood, Siripuram and Wu \cite{OSW}.

\begin{theorem}[{Osgood--Siripuram--Wu \cite[Theorem~4]{OSW}}]\label{thm:osw}
Suppose $n=p^m$. A set $S\subseteq\Z_n$ is universal if and only if, for each $r=1,\ldots,m$, the sizes of the intersections of $S$ with any two residue classes modulo $p^r$ differ by at most one.
\end{theorem}

Note that the complement of a universal sampling set
is also universal. Indeed, every residue class $C$
modulo $p^r$ has cardinality $p^{m-r}$, and hence $|\overline{S}\cap C|=p^{m-r}-|S\cap C|$. Let $C_a$ and $C_b$ be two residue classes modulo $p^r$. Then
\[ ||\overline{S}\cap C_a| - |\overline{S}\cap C_b|| = ||S\cap C_a| - |S\cap C_b||\]
Thus, by Theorem~\ref{thm:osw}, $S$ is universal if and only if its complements $\overline{S}=\Z_n\setminus S$ is universal.

Theorem~\ref{thm:osw} is particularly useful because it translates a linear algebra condition involving determinants into a combinatorial condition involving cardinalities. We need only the following special case. Its structure is especially simple because the number of selected indices is the same in every coset of the subgroup of order $p$.

\begin{corollary}\label{cor:universal}
If $S\subseteq\Z_n$ satisfies $|S\cap R_a|=k$ for all $a$, where $R_a$ is defined by \eqref{eq:blocks}, then $S$ is universal.
\end{corollary}

\begin{proof}
By Theorem~\ref{thm:osw}, it suffices to show that,
for each $r=1,\ldots,m$, the numbers of elements of $S$
in any two residue classes modulo $p^r$ differ by
at most one.

Suppose first that $1\leq r\leq m-1$. Recall that
\[
    R_a=\{a+bp^{m-1}:0\leq b\leq p-1\}.
\]
Since $p^r$ divides $p^{m-1}$, every element of $R_a$
is congruent to $a$ modulo $p^r$. Thus each block $R_a$
is contained entirely in a single residue class
modulo $p^r$.

As the blocks $R_a$ partition $\Z_n$, every residue
class modulo $p^r$ is a disjoint union of
$p^{m-1-r}$ such blocks.
By hypothesis, each block contains exactly $k$
elements of $S$. Hence every residue class modulo
$p^r$ contains exactly
\[
    kp^{m-1-r}
\]
elements of $S$.

For $r=m$, the residue classes modulo $p^m=n$
are singletons, each containing either zero or one
element of $S$.

Therefore, the required condition holds for every
$r=1,\ldots,m$, and Theorem~\ref{thm:osw} implies
that $S$ is universal.
\end{proof}

The uncertainty bounds of Osgood, Siripuram and Wu \cite[Theorem~9]{OSW} can be regarded as an extension of the uncertainty principle of Tao \cite[Theorem~1.1]{Tao} for composite numbers. Applying the bounds to two vectors with supports separated by a universal set gives the following consequence. We state it in the form needed for the proof and include a direct Fourier-matrix argument for completeness.

\begin{lemma}[Two-vector consequence of the OSW uncertainty bounds]
\label{lem:uncertainty}
Let $n=p^m$ and let $S$ be a universal sampling set of
size $d$, where $0<d<n$. If $f,g\in\C^n$ are nonzero
vectors such that
\[
    \supp(f)\subseteq S,\qquad
    \supp(g)\subseteq \Z_n\setminus S,
\]
then
\begin{equation}\label{eq:supportlower}
    |\supp(\widehat f)|+|\supp(\widehat g)|\geq n+2.
\end{equation}
Consequently, $\widehat f(r)\widehat g(-r)$ cannot
vanish identically.
\end{lemma}

\begin{proof}
We first establish a general observation.
Let $U$ be a universal sampling set of size $k$
and let $h$ be a nonzero vector supported on $U$.

Suppose that $\widehat h$ vanishes on a set $T$
of size $k$. Then
\[
    0=\widehat h_T=F[T,U]h_U,
\]
where $h_U$ denotes the restriction of $h$ to $U$.

By the universality of $U$, the matrix $F[U,T]$
is nonsingular. Since the Fourier matrix is symmetric,
\[
    F[T,U]=F[U,T]^{\mathsf T}
\]
is also nonsingular. Consequently, $h_U=0$, contradicting the fact that $h$ is supported on $U$. 

Thus $\widehat h$ has at most $k-1$ zero entries,
and hence
\[
    |\supp(\widehat h)|\geq n-k+1.
\]

We now apply this observation to $f$, which is
supported on the universal set $S$ of size $d$, to obtain
\[
    |\supp(\widehat f)|\geq n-d+1.
\]

Since $\overline{S} = \Z_n\setminus S$ is also universal, applying the same observation to $g$, which is supported on $\overline{S}$ of size $n-d$, gives
\[
    |\supp(\widehat g)|
    \geq n-(n-d)+1=d+1.
\]

Adding these two inequalities, we obtain
\[
    |\supp(\widehat f)|+|\supp(\widehat g)|
    \geq (n-d+1)+(d+1)=n+2,
\]
which proves \eqref{eq:supportlower}.

Finally, if $\widehat f(r)\widehat g(-r)=0$
for every $r\in\Z_n$, then Lemma~\ref{lem:corr} implies
\[
    |\supp(\widehat f)|+|\supp(\widehat g)|\leq n,
\]
contradicting \eqref{eq:supportlower}.
\end{proof}

\section{Balanced separators}\label{sec:balance}

In the preceding section, we showed that a universal sampling
set separating the supports of two nonzero vectors gives a
lower bound on their combined Fourier support sizes.
We now establish an elementary selection lemma that will
enable us to construct such a separator from the block-product
constraints.

For the combinatorial lemma in this section, we allow
$p\geq2$ and $q\geq1$ to be arbitrary integers,
without requiring $p$ to be prime or $q$ to be a
power of $p$.

The following lemma is purely combinatorial and is stated for an
arbitrary partition into equal-sized blocks. In particular,
the block size need not be prime.

\begin{lemma}[Balanced separator]\label{lem:separator}
Let $I$ be a finite set partitioned into blocks
$R_1,\ldots,R_q$, each of size $p\geq2$.
Let $w=(w_j)_{j\in I}$ be a nonzero real vector satisfying
\begin{equation}\label{eq:zerosum}
    \sum_{j\in R_i}w_j=0
    \qquad(i=1,\ldots,q).
\end{equation}
Define the extremal sets
\[
    A=\{j\in I:w_j=\min_{h\in I}w_h\},
    \qquad
    B=\{j\in I:w_j=\max_{h\in I}w_h\}.
\]
Then there exist a subset $S\subseteq I$ and an integer
$1\leq k\leq p-1$ such that
\begin{equation}\label{eq:separator}
    A\subseteq S,\qquad
    S\cap B=\varnothing,\qquad
    |S\cap R_i|=k
    \quad(i=1,\ldots,q).
\end{equation}
\end{lemma}

\begin{proof}
The zero-sum assumption (\ref{eq:zerosum}) and $w\neq0$ imply that $w$
has both positive and negative entries. Write
\[
    \min_{j\in I}w_j=-u,\qquad
    \max_{j\in I}w_j=v,
\]
where $u,v>0$. In particular, the extremal sets
$A$ and $B$ are nonempty and disjoint.

For each block $R_i$, let
\[
    a_i=|A\cap R_i|,\qquad
    b_i=|B\cap R_i|.
\]
These quantities count the numbers of global minima
and global maxima in the block $R_i$, respectively.

To construct the desired set $S$, we must select exactly
$k$ elements from each block, including all elements of
$A$ and excluding all elements of $B$. Such a selection
is possible in the block $R_i$ if and only if
\[
    a_i\leq k\leq p-b_i.
\]
Thus, to make the selection possible simultaneously
in every block, it suffices to find an integer $k$
satisfying
\[
    \max_i a_i\leq k\leq p-\max_i b_i.
\]
In other words, it suffices to prove that
\begin{equation}\label{eq:capacity}
    \max_i a_i+\max_i b_i\leq p.
\end{equation}

We now use the zero-sum condition to establish this
inequality. Fix a block $R_i$. Exactly $a_i$ of its
entries are equal to $-u$, while each of the remaining
$p-a_i$ entries is at most $v$. Hence
\[
    0=\sum_{j\in R_i}w_j
    \leq -a_i u+(p-a_i)v.
\]
Rearranging gives
\[
    a_i\leq\frac{pv}{u+v}.
\]

Similarly, exactly $b_i$ entries in $R_i$ are equal
to $v$, while each of the remaining $p-b_i$ entries
is at least $-u$. Therefore,
\[
    0=\sum_{j\in R_i}w_j
    \geq b_i v-(p-b_i)u,
\]
which gives
\[
    b_i\leq\frac{pu}{u+v}.
\]

Crucially, these upper bounds are independent of the
choice of block. Taking maxima over all blocks yields
\[
    \max_i a_i\leq\frac{pv}{u+v},
    \qquad
    \max_i b_i\leq\frac{pu}{u+v}.
\]
Adding these inequalities, we obtain
\[
    \max_i a_i+\max_i b_i
    \leq\frac{pv+pu}{u+v}=p,
\]
which establishes \eqref{eq:capacity}.

We may therefore choose
\[
    k=\max_i a_i.
\]
Since $A$ and $B$ are nonempty, we have
$1\leq k\leq p-1$. Moreover, for every block $R_i$,
\[
    a_i\leq k\leq p-b_i.
\]

For each $i$, include all $a_i$ elements of $A\cap R_i$
and choose another $k-a_i$ elements from
$R_i\setminus(A\cup B)$. This is possible because
\[
    |R_i\setminus(A\cup B)|
    =p-a_i-b_i\geq k-a_i.
\]
Taking the union of these selections over all blocks
gives a set $S$ satisfying \eqref{eq:separator}.
\end{proof}

\begin{example}
Consider three blocks of size three, whose corresponding
entries of $w$ are
\[
\begin{array}{c|rrr}
    R_1 & -2 & 1 & 1\\
    R_2 & -1 & -1 & 2\\
    R_3 & 0 & 0 & 0
\end{array}
\]
Notice that the entries in each block sum to zero.
The global minimum is $-2$, occurring in the first block,
and the global maximum is $2$, occurring in the second
block.

In this case,
\[
    (a_1,a_2,a_3)=(1,0,0),\qquad
    (b_1,b_2,b_3)=(0,1,0).
\]
Thus we may choose $k=\max_i a_i=1$.
Selecting the first entry of each block gives a set
containing the global minimum, avoiding the global
maximum, and meeting every block exactly once.

For the coset partition of $\Z_9$, such a separator
is a universal sampling set by
Corollary~\ref{cor:universal}.
\end{example}

\section{Finiteness of constrained cyclic roots}
\label{sec:finiteness}

We now bring together the results of Sections~2 and~3
to establish our main finiteness theorem.

Let $n=p^m$, where $p$ is prime, and write $q=p^{m-1}$.
Let $\mathcal V_n$ denote the algebraic subset of
$(\C^\times)^n$ consisting of all solutions of
\eqref{eq:cyclic}, without imposing any block-product
constraints. Define the block-product map
\[
    \mathcal B:\mathcal V_n\longrightarrow(\C^\times)^q,
    \qquad
    \mathcal B(z)_a=\prod_{j\in R_a}z_j,
\]
where the blocks $R_a$ are defined by \eqref{eq:blocks}. Recall that the sets $R_a$ are precisely the cosets of $R_0$, the
unique subgroup of order $p$ in $\Z_n$.

Our aim is to show that, for any prescribed nonzero
constants $c_0,\ldots,c_{q-1}$, the fibre
\[
    \mathcal B^{-1}(c_0,\ldots,c_{q-1})
\]
is finite. Rather than studying each fibre separately,
we establish the stronger statement that the map
$\mathcal B$ is proper. This implies that every fibre
is compact, and finiteness then follows from the
classical result that a compact complex affine
algebraic set is finite
\cite[Theorem~3.1]{Haagerup}.

Our proof adapts Haagerup's finiteness and properness
arguments \cite[Lemmas~3.4 and~5.1]{Haagerup}.
The central idea is to assume the existence of an
escaping sequence of solutions and to derive a
contradiction. By suitably normalizing the solutions
and their coordinatewise reciprocals, one obtains
two nonzero limiting vectors $f$ and $g$ satisfying
\[
    f_jg_j=0
    \qquad(j\in\Z_n),
\]
and
\[
    \widehat f(r)\widehat g(-r)=0
    \qquad(r\in\Z_n).
\]
At prime orders, this limiting configuration is
impossible by the additive uncertainty principle.
At composite orders, however, disjointness of the
supports in both domains is no longer sufficient
to obtain a contradiction.

The key to overcoming this difficulty is to retain
the additional information provided by the block-product constraints. To this end, we introduce
a further normalization of the escaping sequence,
using the logarithms of the coordinate moduli.
This yields a nonzero real vector $w$ whose entries
sum to zero within each block. Moreover, the support
of $f$ is contained in the set of indices at which
$w$ attains its minimum, while the support of $g$
is contained in the set of indices at which $w$
attains its maximum.

The balanced separator lemma (Lemma~\ref{lem:separator})
then enables us to construct a set $S$ separating
the supports of $f$ and $g$ and containing the same
number of elements from each block. By
Corollary~\ref{cor:universal}, this set is universal.
Consequently, the uncertainty bounds in
Lemma~\ref{lem:uncertainty} yield
\[
    |\supp(\widehat f)|+|\supp(\widehat g)|
    \geq n+2,
\]
contradicting the disjointness of the reflected
Fourier supports.

In this way, the block-product constraints allow
us to recover the essential contradiction in
Haagerup's finiteness argument at prime-power orders.

We work throughout with the usual complex topology.
Recall that a continuous map is called proper if
the inverse image of every compact set is compact.

\begin{theorem}\label{thm:proper}
The block-product map $\mathcal B$ is proper.
\end{theorem}

\begin{proof}
Let $K\subseteq(\C^\times)^q$ be compact.
We wish to show that $\mathcal B^{-1}(K)$ is compact.

Since $\mathcal V_n$ is closed in $(\C^\times)^n$
and $\mathcal B$ is continuous, $\mathcal B^{-1}(K)$
is closed in $(\C^\times)^n$.
Thus, it suffices to show that the moduli of the
coordinates of points in $\mathcal B^{-1}(K)$
are uniformly bounded above and bounded away from zero.

Suppose, for a contradiction, that this is not the case.
Then there exists a sequence
$z^{(s)}\in\mathcal B^{-1}(K)$ such that, for some
$j\in\Z_n$,
\[
    |z_j^{(s)}|\longrightarrow 0
    \qquad\text{or}\qquad
    |z_j^{(s)}|\longrightarrow\infty.
\]
In particular,
\begin{equation}\label{eq:escaping}
    L_s:=\max_{j\in\Z_n}
    \left|\log|z_j^{(s)}|\right|
    \longrightarrow\infty.
\end{equation}

\medskip
\noindent
\textbf{Step 1: Extract the logarithmic growth rates.}

After discarding finitely many terms if necessary,
we may assume that $L_s>0$. Define
\[
    w_j^{(s)}
    =-\frac{\log|z_j^{(s)}|}{L_s},
    \qquad j\in\Z_n.
\]
By the definition of $L_s$, we have
\[
    \|w^{(s)}\|_\infty=1.
\]
Since the sequence $(w^{(s)})$ lies in the compact
cube $[-1,1]^n$, we may pass to a subsequence such that
\[
    w^{(s)}\longrightarrow w.
\]
By continuity of the infinity norm,
$\|w\|_\infty=1$, and hence $w\neq0$.

We now use the block-product constraints.
For every coset block $R_a$, we have
\begin{align*}
    \sum_{j\in R_a}w_j^{(s)}
    &=-\frac{1}{L_s}
        \sum_{j\in R_a}\log|z_j^{(s)}|\\
    &=-\frac{1}{L_s}
        \log\left|\prod_{j\in R_a}z_j^{(s)}\right|\\
    &=-\frac{\log|\mathcal B(z^{(s)})_a|}{L_s}.
\end{align*}
Since $\mathcal B(z^{(s)})\in K$ and $K$ is a compact
subset of $(\C^\times)^q$, the quantities
$\log|\mathcal B(z^{(s)})_a|$ are uniformly bounded.
Together with $L_s\to\infty$, this gives
\begin{equation}\label{eq:limitzerosum}
    \sum_{j\in R_a}w_j=0,
    \qquad a=0,\ldots,q-1.
\end{equation}

Thus $w$ is a nonzero real vector whose entries
sum to zero within each coset block.

Let
\[
    A=\{j\in\Z_n:w_j=\min_i w_i\},
    \qquad
    B=\{j\in\Z_n:w_j=\max_i w_i\}
\]
be the minimum and maximum sets of $w$, respectively.
By \eqref{eq:limitzerosum} and $w\neq0$, we have
\[
    \min_i w_i<0<\max_i w_i.
\]
In particular, $A$ and $B$ are nonempty and disjoint.

\medskip
\noindent
\textbf{Step 2: Extract the limiting vectors
and locate their supports.}

Following Haagerup's normalization argument, define
\[
    M_s=\max_{j\in\Z_n}|z_j^{(s)}|,
    \qquad
    N_s=\max_{j\in\Z_n}\left|\frac{1}{z_j^{(s)}}\right|,
\]
and consider the normalized vectors
\[
    f_j^{(s)}=\frac{z_j^{(s)}}{M_s},
    \qquad
    g_j^{(s)}=\frac{1}{N_sz_j^{(s)}}.
\]
By construction,
\[
    \|f^{(s)}\|_\infty
    =\|g^{(s)}\|_\infty=1.
\]
Thus both sequences lie in the closed unit ball $D = \{ x \in \C^n:  \|x\|_\infty \le 1\}$ which is compact. Passing to a further common convergent subsequence, we may assume
that
\[
    f^{(s)}\longrightarrow f,
    \qquad
    g^{(s)}\longrightarrow g.
\]
Since every subsequence of a convergent sequence
converges to the same limit, we retain the convergence
$w^{(s)}\to w$. By continuity of the infinity norm,
\[
    \|f\|_\infty=\|g\|_\infty=1.
\]
In particular, both $f$ and $g$ are nonzero.

We claim that
\begin{equation}\label{eq:extremalsupports}
    \supp(f)\subseteq A,
    \qquad
    \supp(g)\subseteq B.
\end{equation}

To prove the first inclusion, recall that
\[
    |z_j^{(s)}|
    =\exp\bigl(-L_sw_j^{(s)}\bigr).
\]
It follows that
\[
    M_s=\exp\left(-L_s\min_i w_i^{(s)}\right),
\]
and hence
\[
    |f_j^{(s)}|
    =\exp\left(
        -L_s\left(w_j^{(s)}-\min_i w_i^{(s)}\right)
    \right).
\]

Suppose that $j\notin A$. Since $w^{(s)}\to w$,
we have
\[
    w_j^{(s)}-\min_i w_i^{(s)}
    \longrightarrow w_j-\min_i w_i>0.
\]
Thus there exists a constant $\varepsilon>0$
such that, for all sufficiently large $s$,
\[
    w_j^{(s)}-\min_i w_i^{(s)}
    \geq\varepsilon.
\]
Consequently,
\[
    |f_j^{(s)}|
    \leq e^{-\varepsilon L_s}
    \longrightarrow0.
\]
Therefore $f_j=0$, proving that $\supp(f)\subseteq A$.

Similarly, since
\[
    \left|\frac{1}{z_j^{(s)}}\right|
    =\exp\bigl(L_sw_j^{(s)}\bigr),
\]
we obtain
\[
    N_s=\exp\left(L_s\max_i w_i^{(s)}\right)
\]
and
\[
    |g_j^{(s)}|
    =\exp\left(
        -L_s\left(\max_i w_i^{(s)}-w_j^{(s)}\right)
    \right).
\]
If $j\notin B$, then
\[
    \max_i w_i^{(s)}-w_j^{(s)}
    \longrightarrow\max_i w_i-w_j>0.
\]
The same argument shows that $g_j=0$.
Hence $\supp(g)\subseteq B$, completing the proof
of \eqref{eq:extremalsupports}.

\medskip
\noindent
\textbf{Step 3: Derive the Fourier support upper bound.}

Since $z^{(s)}\in\mathcal V_n$, the cyclic-root
equations give
\[
    \sum_{j\in\Z_n}
    \frac{z_{j+\ell}^{(s)}}{z_j^{(s)}}=0
    \qquad(\ell\neq0).
\]
By the definitions of $f^{(s)}$ and $g^{(s)}$,
we therefore have
\[
    \sum_{j\in\Z_n}f_{j+\ell}^{(s)}g_j^{(s)}
    =
    \frac{1}{M_sN_s}
    \sum_{j\in\Z_n}
    \frac{z_{j+\ell}^{(s)}}{z_j^{(s)}}
    =0
    \qquad(\ell\neq0).
\]
Taking limits yields
\[
    \sum_{j\in\Z_n}f_{j+\ell}g_j=0
    \qquad(\ell\neq0).
\]

Moreover, since $A\cap B=\varnothing$,
equation \eqref{eq:extremalsupports} implies that
$f_jg_j=0$ for every $j\in\Z_n$.
Thus the above identity also holds for $\ell=0$.

Consequently,
\[
    \sum_{j\in\Z_n}f_{j+\ell}g_j=0
    \qquad(\ell\in\Z_n).
\]
By Lemma~\ref{lem:corr}, we obtain
\[
    \widehat f(r)\widehat g(-r)=0
    \qquad(r\in\Z_n).
\]
In particular,
\begin{equation}\label{eq:fourierupper}
    |\supp(\widehat f)|
    +|\supp(\widehat g)|
    \leq n.
\end{equation}

\medskip
\noindent
\textbf{Step 4: Construct a universal separator
and obtain a contradiction.}

We now exploit the additional information provided
by the logarithmic growth vector $w$.

By \eqref{eq:limitzerosum}, the hypotheses of the
balanced separator lemma (Lemma~\ref{lem:separator})
are satisfied.
Hence there exist a subset $S\subseteq\Z_n$
and an integer $1\leq k\leq p-1$ such that
\[
    A\subseteq S,\qquad B\subseteq \Z_n \setminus S,
\]
and
\[
    |S\cap R_a|=k
    \qquad(a=0,\ldots,q-1).
\]
Since $S$ contains exactly $k$ elements from each
coset block, Corollary~\ref{cor:universal} implies
that $S$ is a universal sampling set.

By \eqref{eq:extremalsupports}, we have
\[
    \supp(f)\subseteq A\subseteq S,
    \qquad
    \supp(g)\subseteq B\subseteq \Z_n \setminus S.
\]
Since $f$ and $g$ are nonzero,
Lemma~\ref{lem:uncertainty} gives
\begin{equation}\label{eq:fourierlower}
    |\supp(\widehat f)|
    +|\supp(\widehat g)|
    \geq n+2.
\end{equation}
Combining \eqref{eq:fourierupper} and
\eqref{eq:fourierlower}, we obtain
\[
    n+2
    \leq|\supp(\widehat f)|+|\supp(\widehat g)|
    \leq n,
\]
a contradiction.

Therefore, no sequence satisfying
\eqref{eq:escaping} exists.
Consequently, there are constants $0<c\leq C<\infty$
such that
\[
    c\leq|z_j|\leq C
\]
for every $z\in\mathcal B^{-1}(K)$ and every
$j\in\Z_n$.

It follows that $\mathcal B^{-1}(K)$ is a closed
subset of the compact set
\[
    \{z\in\C^n:c\leq|z_j|\leq C
        \text{ for every }j\in\Z_n\}.
\]
Hence $\mathcal B^{-1}(K)$ is compact.
Since $K$ was arbitrary, the map $\mathcal B$ is proper.
\end{proof}

We now turn to the algebraic consequences of properness.
For this purpose, we recall the following classical
result (see \cite[Theorem~3.1]{Haagerup}).

\begin{lemma}\label{lem:compactfinite}
Every compact affine algebraic subset of $\C^N$
is finite.
\end{lemma}

\begin{corollary}[Finiteness and algebraicity]
\label{cor:finiteness}
For every $c=(c_0,\ldots,c_{q-1})\in(\C^\times)^q$,
the fibre $\mathcal B^{-1}(c)$ is finite.
Moreover, if $c_0,\ldots,c_{q-1}$ are algebraic,
then every coordinate of every point in
$\mathcal B^{-1}(c)$ is algebraic.
\end{corollary}

\begin{proof}
Since the singleton $\{c\}$ is compact,
Theorem~\ref{thm:proper} implies that the fibre
$\mathcal B^{-1}(c)$ is compact.

To realize this fibre as a complex affine algebraic set,
we introduce auxiliary variables $y_j$, $j\in\Z_n$,
and consider the polynomial system
\begin{align}
    z_jy_j&=1
    &&(j\in\Z_n),\label{eq:affine1}\\
    \sum_{j\in\Z_n}z_{j+\ell}y_j&=0
    &&(\ell\in\Z_n\setminus\{0\}),\label{eq:affine2}\\
    \prod_{j\in R_a}z_j&=c_a
    &&(a=0,\ldots,q-1).\label{eq:affine3}
\end{align}

Let $X_c\subseteq\C^{2n}$ be the solution set of
this polynomial system. All three equations are ordinary polynomial equations in the \(2n\) variables $z_0$, $\ldots$, $z_{n-1}$, $y_0$, $\ldots$, $y_{n-1}$. Therefore, $X_c$ is a complex affine algebraic set.

By \eqref{eq:affine1},
we have $z_j\neq0$ and $y_j=1/z_j$ for every
$j\in\Z_n$. The map
\[
    \phi:\mathcal B^{-1}(c)\longrightarrow X_c,
    \qquad
    z\longmapsto \bigl(z,(1/z_j)_{j\in\Z_n}\bigr)
\]
is a continuous bijection. Since $\mathcal B^{-1}(c)$
is compact and $X_c$ is its continuous image,
$X_c$ is compact.

By Lemma~\ref{lem:compactfinite}, the affine algebraic
set $X_c$ is finite. By the bijectivity of $\phi$,
the fibre $\mathcal B^{-1}(c)$ is also finite.

Now suppose that $c_0,\ldots,c_{q-1}$ are algebraic.
Then the polynomial system
\eqref{eq:affine1}--\eqref{eq:affine3}
has coefficients in $\overline{\mathbb Q}$.
Since its complex solution set $X_c$ is finite,
standard elimination theory implies that every
coordinate of every point in $X_c$ is algebraic
(see also the proof of Theorem~7.4 in \cite{GMR}).
Consequently,
\[
    \mathcal B^{-1}(c)
    \subseteq\overline{\mathbb Q}^{\,n}.
\]
\end{proof}

The preceding corollary establishes that imposing
the coset-product constraints restores finiteness
at prime-power orders. More importantly for our
application, algebraic coset products force the
coordinates of every solution to be algebraic.
In the next section, we apply this observation
to the spectral phases of circulant quantum walks,
where the algebraicity of these phases, together
with the Gelfond--Schneider theorem, imposes a strong
restriction on the adjacency spectrum.

\section{Applications to uniform mixing}
\label{sec:applications}

We now apply the finiteness theorem established in
Section~\ref{sec:finiteness} to the problem of instantaneous
uniform mixing on circulant graphs.

Our approach follows the general strategy of Godsil,
Mullin and Roy \cite{GMR}, who combined Haagerup's
finiteness theorem with the Gelfond--Schneider theorem
to rule out uniform mixing on cycles of prime order
greater than three. 

The additional ingredient in our approach is the
finiteness of the solution set subject to the
coset-product constraints. As we shall see, this
allows the finiteness--algebraicity argument of
Godsil, Mullin and Roy to be extended to prime-power
orders.

We first establish the connection between uniform
mixing and the cyclic-root equations in the general
setting of circulant graphs.

In the next two subsections, $n\geq2$ is an arbitrary integer.
We do not impose the prime-power assumption until
Subsection~5.3.

\subsection{Spectral phases of circulant quantum walks}

Let $X=\operatorname{Cay}(\Z_n,D)$ be a circulant
graph with adjacency matrix $A$, where
$D=-D$ and $0\notin D$.
Write $\zeta=e^{2\pi i/n}$.

For each $j\in\Z_n$, let $v_j\in\C^n$ be the
vector whose coordinate indexed by $u\in\Z_n$ is
\[
    (v_j)_u=\zeta^{ju}.
\]
Then
\begin{align*}
    (Av_j)_u
    &=\sum_{d\in D}\zeta^{j(u+d)}\\
    &=\left(\sum_{d\in D}\zeta^{jd}\right)\zeta^{ju}.
\end{align*}
Thus $v_j$ is an eigenvector of $A$ with eigenvalue
\begin{equation}\label{eq:circulanteigenvalues}
    \lambda_j=\sum_{d\in D}\zeta^{jd}.
\end{equation}
Since $D=-D$, all the eigenvalues $\lambda_j$ are real.

Recall that the Fourier matrix $F$ has entries
$F_{u,j}=\zeta^{uj}$ and satisfies $F^*F=nI$.
Consequently,
\[
    A=\frac1n F
    \operatorname{diag}(\lambda_0,\ldots,\lambda_{n-1})
    F^*.
\]
The transition matrix of the continuous-time quantum
walk is therefore
\[
    U(t)=e^{itA}
    =\frac1n F
    \operatorname{diag}(z_0,\ldots,z_{n-1})F^*,
\]
where
\begin{equation}\label{eq:spectralphases}
    z_j=e^{it\lambda_j},
    \qquad j\in\Z_n.
\end{equation}
We refer to the $z_j$ as the spectral phases of
the quantum walk.

In particular,
\[
    U(t)_{u,v}
    =\frac1n\sum_{j\in\Z_n}z_j\zeta^{j(u-v)}
    =\frac1n\widehat z(u-v).
\]
It follows that uniform mixing occurs at time $t$
if and only if
\begin{equation}\label{eq:flatfourier}
    |\widehat z(r)|^2=n
    \qquad(r\in\Z_n).
\end{equation}

The following lemma is the circulant version of
Theorem~2.3 of Cao and Zhu \cite{CZ}.
We include a proof for completeness.

\begin{lemma}\label{lem:spectralphases}
Let $X$ be a circulant graph with spectral phases
$z_j=e^{it\lambda_j}$.
Then $X$ admits uniform mixing at time $t$ if and only if
\begin{equation}\label{eq:phasecorrelation}
    \sum_{j\in\Z_n}\frac{z_{j+\ell}}{z_j}=0
    \qquad(\ell\in\Z_n\setminus\{0\}).
\end{equation}
\end{lemma}

\begin{proof}
Since the eigenvalues $\lambda_j$ are real,
we have $|z_j|=1$ and hence $\overline{z_j}=1/z_j$.
Expanding the squared modulus of the Fourier transform,
we obtain
\begin{align*}
    |\widehat z(r)|^2
    &=\sum_{j,k\in\Z_n}
        z_j\overline{z_k}\zeta^{r(j-k)}\\
    &=\sum_{\ell\in\Z_n}\zeta^{r\ell}
        \sum_{k\in\Z_n}\frac{z_{k+\ell}}{z_k}.
\end{align*}
Define
\[
    h_\ell=\sum_{k\in\Z_n}\frac{z_{k+\ell}}{z_k}.
\]
The preceding identity can be written as
\[
    |\widehat z(r)|^2=\widehat h(r).
\]
Since $h_0=n$, the invertibility of the Fourier
transform implies that
\[
    |\widehat z(r)|^2=n
    \qquad(r\in\Z_n)
\]
if and only if
\[
    h_\ell=0
    \qquad(\ell\in\Z_n\setminus\{0\}).
\]
The desired equivalence now follows from
\eqref{eq:flatfourier}.
\end{proof}

Thus, whenever a circulant graph admits uniform
mixing, its spectral phases form a point of the
algebraic set $\mathcal V_n$ introduced in
Section~\ref{sec:finiteness}.

\subsection{From algebraic phases to integral spectra}

We next recall the Gelfond--Schneider theorem:
if $\alpha$ and $\beta$ are algebraic numbers,
with $\alpha\notin\{0,1\}$ and $\beta$ irrational,
then every value of $\alpha^\beta$ is transcendental.

The following consequence is the spectral-phase
version of the transcendence argument used by
Godsil, Mullin and Roy
\cite[Theorem~3.4]{GMR}.

\begin{lemma}\label{lem:transcendence}
Let $\alpha$ and $\beta$ be real algebraic numbers,
where $\alpha\neq0$ and $\beta/\alpha\notin\Q$.
Then, for any nonzero real number $t$, the two numbers
\[
    e^{it\alpha}\qquad\text{and}\qquad e^{it\beta}
\]
cannot both be algebraic.
\end{lemma}

\begin{proof}
Suppose, for a contradiction, that both numbers
are algebraic. Put
\[
    a=e^{it\alpha},
    \qquad b=\frac{\beta}{\alpha}.
\]
Then $b$ is algebraic and irrational.

If $a\neq1$, then, using $it\alpha$ as a logarithm
of $a$, we see that
\[
    e^{it\beta}
    =\exp(b\,it\alpha) = a^b.
\]
By the Gelfond--Schneider theorem, this number is
transcendental, a contradiction.

If $a=1$, then
\[
    t\alpha=2k\pi
\]
for some nonzero integer $k$.
Consequently,
\[
    e^{it\beta}
    =\exp(2k\pi i b) = (-1)^{2kb}.
\]
Since $2kb$ is algebraic and irrational, the
Gelfond--Schneider theorem again implies that
$e^{it\beta}$ is transcendental, a contradiction.
\end{proof}

Recall that a graph is integral if all its adjacency
eigenvalues are integers.

\begin{corollary}\label{cor:algebraicintegral}
Let $X$ be a regular graph of positive degree with
adjacency eigenvalues $\lambda_0,\ldots,\lambda_{n-1}$.
If, for some nonzero real number $t$, all the spectral
phases
\[
    e^{it\lambda_j},\qquad j=0,\ldots,n-1,
\]
are algebraic, then $X$ is integral.
\end{corollary}

\begin{proof}
Let $d>0$ be the degree of $X$.
Since $X$ is regular, $d$ is an adjacency eigenvalue.
Moreover, every adjacency eigenvalue is an algebraic
integer, since it is a root of the monic characteristic
polynomial of the integer matrix $A$.

By Lemma~\ref{lem:transcendence}, the algebraicity of
$e^{itd}$ and $e^{it\lambda_j}$ implies that
\[
    \frac{\lambda_j}{d}\in\Q
\]
for every $j$.
Since $d$ is an integer, every $\lambda_j$ is rational.
Being both rational and an algebraic integer,
$\lambda_j$ must be an integer.
\end{proof}

\subsection{Uniform mixing on prime-power cycles}

We now return to the prime-power setting
$n=p^m$, with $q=p^{m-1}$, and consider circulant
graphs whose connection sets consist entirely of
units modulo $n$. Let $\Z_n^\times$ denote the multiplicative group
of units of $\Z_n$, namely,
\[
    \Z_n^\times=\{d\in\Z_n:\gcd(d,n)=1\}.
\]

The following theorem is the main spectral consequence
of our finiteness result.

\begin{theorem}\label{thm:integrality}
Let $n=p^m$, where $p$ is prime and $m\geq1$.
Let $D$ be a nonempty symmetric subset of $\Z_n^\times$.
If the circulant graph
\[
    X=\operatorname{Cay}(\Z_n,D)
\]
admits instantaneous uniform mixing, then $X$
is integral.
\end{theorem}

\begin{proof}
Suppose that $X$ admits uniform mixing at time $t>0$.
By \eqref{eq:circulanteigenvalues}, its adjacency
eigenvalues are
\[
    \lambda_j=\sum_{d\in D}\zeta^{jd},
    \qquad j\in\Z_n,
\]
where $\zeta=e^{2\pi i/n}$.

We first establish the coset-product constraints
satisfied by the spectral phases.
Recall that the coset blocks are
\[
    R_a=\{a+bq:0\leq b\leq p-1\},
    \qquad a=0,\ldots,q-1.
\]

Since $D\subseteq\Z_n^\times$, every $d\in D$
is coprime to $p$. Hence $\zeta^{qd}$ is a
primitive $p$th root of unity, and therefore
\[
    \sum_{b=0}^{p-1}(\zeta^{qd})^b=0.
\]
It follows that, for every coset block $R_a$,
\begin{align*}
    \sum_{j\in R_a}\lambda_j
    &=\sum_{b=0}^{p-1}\lambda_{a+bq}\\
    &=\sum_{b=0}^{p-1}\sum_{d\in D}
        \zeta^{(a+bq)d}\\
    &=\sum_{d\in D}\zeta^{ad}
        \sum_{b=0}^{p-1}(\zeta^{qd})^b\\
    &=0.
\end{align*}

Consequently, the spectral phases $z_j=e^{it\lambda_j}$
satisfy
\begin{equation}\label{eq:spectralblockproducts}
    \prod_{j\in R_a}z_j
    =\exp\left(it\sum_{j\in R_a}\lambda_j\right)
    =1
\end{equation}
for every $a=0,\ldots,q-1$.

On the other hand, since uniform mixing occurs at
time $t$, Lemma~\ref{lem:spectralphases} implies that
\[
    \sum_{j\in\Z_n}\frac{z_{j+\ell}}{z_j}=0
    \qquad(\ell\in\Z_n\setminus\{0\}).
\]
Thus $z=(z_0,\ldots,z_{n-1})$ belongs to the fibre
\[
    \mathcal B^{-1}(1,\ldots,1).
\]

Since the prescribed coset products are algebraic,
Corollary~\ref{cor:finiteness} implies that every
spectral phase $z_j=e^{it\lambda_j}$ is algebraic.

Finally, $X$ is a regular graph of positive degree.
By Corollary~\ref{cor:algebraicintegral}, all its
adjacency eigenvalues are integers.
\end{proof}

We now apply this theorem to cycles.

\begin{theorem}\label{thm:primepowercycles}
Let $n=p^m\geq3$, where $p$ is prime.
Then the cycle $C_n$ admits instantaneous uniform
mixing if and only if $n=3$ or $n=4$.
\end{theorem}

\begin{proof}
Since
\[
    C_n=\operatorname{Cay}(\Z_n,\{-1,1\}),
\]
and both $1$ and $-1$ are units modulo $n$,
Theorem~\ref{thm:integrality} applies.

Suppose that $C_n$ admits uniform mixing.
Then all its adjacency eigenvalues
\[
    \lambda_j=2\cos\left(\frac{2\pi j}{n}\right),
    \qquad j\in\Z_n,
\]
must be integers.

In particular,
\[
    \lambda_1=2\cos\left(\frac{2\pi}{n}\right)
\]
must be an integer.

If $n=5$, then $0<\lambda_1<1$.
If $n\geq7$, then $1<\lambda_1<2$.
Thus $\lambda_1$ is not an integer in either case.

Since $6$ is not a prime power, the only remaining
possibilities are $n=3$ and $n=4$.

It is well known that $C_3$ and $C_4$ admit uniform
mixing at times $2\pi/9$ and $\pi/4$, respectively
(see \cite{ABTW,GMR}).
Hence the desired classification follows.
\end{proof}

The nonexistence of uniform mixing on cycles of
prime order greater than three, as well as on even
cycles of order at least six, was established by
Godsil, Mullin and Roy \cite{GMR}.
The case $C_9$ was recently settled by Cao and Zhu
\cite{CZ}.
Theorem~\ref{thm:primepowercycles} provides a unified
argument covering all prime-power orders, including
the remaining odd composite prime-power orders.

A graph on $n$ vertices is said to admit arbitrarily
accurate approximate uniform mixing if, for every
$\varepsilon>0$, there exists a time $t$ such that
\[
    \left\|
        U(t)\circ\overline{U(t)}-\frac1nJ
    \right\|_F<\varepsilon,
\]
where $\circ$ denotes entrywise multiplication,
$J$ is the all-ones matrix and $\|\cdot\|_F$
denotes the Frobenius norm.

Combining Theorem~\ref{thm:primepowercycles} with
Theorem~5.4 of Cao and Zhu \cite{CZ}, we obtain
the following consequence.

\begin{corollary}\label{cor:approx}
For every odd prime $p$, the cycle $C_{p^2}$ admits
arbitrarily accurate approximate uniform mixing,
but does not admit instantaneous uniform mixing.
\end{corollary}

\begin{proof}
The approximation assertion follows from
\cite[Theorem~5.4]{CZ}.
The nonexistence of instantaneous uniform mixing
follows from Theorem~\ref{thm:primepowercycles},
since $p^2\geq9$.
\end{proof}

\subsection{Classification of unit-supported circulants}

The integrality obstruction established above also
leads to a classification of circulant graphs of
prime-power order whose connection sets consist
entirely of units.

\begin{theorem}\label{thm:circulantclassification}
Let $n=p^m\geq2$, where $p$ is prime, and let
$D$ be a nonempty symmetric subset of $\Z_n^\times$.
Then
\[
    X=\operatorname{Cay}(\Z_n,D)
\]
admits instantaneous uniform mixing if and only if
$X$ is isomorphic to $K_2$, $K_3$ or $C_4$.
\end{theorem}

\begin{proof}
Suppose that $X$ admits uniform mixing.
By Theorem~\ref{thm:integrality}, all its adjacency
eigenvalues are integers.

Since $\zeta$ is a primitive $n$th root of unity,
the Galois group of the cyclotomic extension
$\Q(\zeta)/\Q$ is isomorphic to $\Z_n^\times$.
In particular, for every unit $u\in\Z_n^\times$,
there is a Galois automorphism
\[
    \sigma_u:\Q(\zeta)\longrightarrow\Q(\zeta),
    \qquad \zeta\longmapsto\zeta^u.
\]
Applying $\sigma_u$ to
\[
    \lambda_j=\sum_{d\in D}\zeta^{jd}
\]
gives
\[
    \sigma_u(\lambda_j)=\lambda_{uj}.
\]
Since $\lambda_j$ is an integer, it is fixed by
every Galois automorphism. Hence
\[
    \lambda_{uj}=\lambda_j
    \qquad(j\in\Z_n,\ u\in\Z_n^\times).
\]

Let $\mathbf{1}_D$ denote the indicator function
of $D$. By \eqref{eq:circulanteigenvalues},
\[
    \widehat{\mathbf{1}_D}(j)=\lambda_j.
\]
The Fourier inversion formula therefore gives
\[
    \mathbf{1}_D(x)
    =\frac1n\sum_{j\in\Z_n}\lambda_j\zeta^{-jx}.
\]
For every unit $u$, we obtain
\begin{align*}
    \mathbf{1}_D(ux)
    &=\frac1n\sum_{j\in\Z_n}
        \lambda_j\zeta^{-jux}\\
    &=\frac1n\sum_{k\in\Z_n}
        \lambda_{u^{-1}k}\zeta^{-kx}\\
    &=\frac1n\sum_{k\in\Z_n}
        \lambda_k\zeta^{-kx}\\
    &=\mathbf{1}_D(x).
\end{align*}

Thus $D$ is invariant under multiplication by
every unit modulo $n$.
Since the group $\Z_n^\times$ acts transitively
on itself and $D$ is nonempty, we must have
\[
    D=\Z_n^\times.
\]

Two vertices $x,y\in\Z_n$ are therefore adjacent
if and only if $x-y$ is not divisible by $p$,
or equivalently, if and only if they belong to
different residue classes modulo $p$.

Hence $X$ is the complete $p$-partite graph with
parts of equal size $p^{m-1}$.

By the classification of Ahmadi, Belk, Tamon and
Wendler \cite{ABTW}, the only balanced complete
multipartite graphs admitting instantaneous uniform
mixing are $K_2$, $K_3$, $K_4$ and $C_4$.
Among these, $K_4$ cannot arise from the above
construction, since $p$ is prime.

Consequently, $X$ is isomorphic to $K_2$, $K_3$
or $C_4$.

Conversely, each of these three graphs admits
instantaneous uniform mixing and has a circulant
representation of the required form.
\end{proof}

The classification of balanced complete multipartite
graphs admitting uniform mixing is due to Ahmadi,
Belk, Tamon and Wendler \cite{ABTW}.
The additional content of
Theorem~\ref{thm:circulantclassification} is that
our integrality obstruction excludes all other
circulant graphs of prime-power order whose
connection sets consist entirely of units.

\section{Concluding remarks}\label{sec:conclusion}

The main contribution of this paper is to show that
suitable coset-product constraints restore finiteness
of cyclic-root systems at prime-power orders.
The key ingredient is a balanced separator of the
extremal supports, which allows Haagerup's limiting
argument to be combined with universal Fourier sampling.
This yields a proof of the prime-power cycle uniform
mixing conjecture using classical methods, as well as
a classification of unit-supported circulants admitting
instantaneous uniform mixing.

The properness argument suggests a broader framework
for studying constrained cyclic-root systems. It would
be interesting to identify other partitions that admit
universal separators, and to determine whether analogous
constraints can be exploited to study uniform mixing
on more general circulant graphs.

\section*{Acknowledgements}

The authors acknowledge the use of OpenAI's ChatGPT
in exploring mathematical ideas, developing proof
strategies and improving the exposition. The authors take full responsibility
for the results presented in this paper.

\end{document}